\documentclass{birkjour}
\usepackage{amsmath,amssymb,epsfig,color, amsthm, mathrsfs}
\usepackage{wrapfig,lipsum,floatrow,sidecap,comment}
\usepackage{graphicx}
\usepackage{multirow}
\usepackage{hhline}
\usepackage{url}
\usepackage{soul}
\usepackage{ulem}

 \newtheorem{thm}{Theorem}[section]
 
 \newtheorem{lem}[thm]{Lemma}

\newcommand{\R}{\mathbb R}
\newcommand{\C}{\mathbb C}
\newcommand{\Z}{\mathbb Z}

\newcommand{\G}{\mathcal G}

 \theoremstyle{definition}

 \theoremstyle{remark}
 \newtheorem{rem}[thm]{Remark}
 \numberwithin{equation}{section}
\usepackage{hyperref}

\begin{document}

\title[An Example for birkjour]
 {Critical Sampling for Bandlimited Gabor Phase Retrieval}

\author{Yali Dong}

\address{%
School of Mathematics  \\
Zhengzhou University of Aeronautics\\
Zhengzhou \\
China}

\email{yldong2022@163.com}

\thanks{This work was supported by Nation Natural Science Foundation of China (Grant Nos. 12471131; 12501174), China Scholarship Council (CSC) (Grant No. 202406200134).}
\author{Rui Liu}
\address{School of Mathematical Sciences and LMPC\br
Nankai University \br
Tianjin \br
China}
\email{ruiliu@nankai.edu.cn}

\author{Heying Wang}
\address{School of Mathematical Sciences and LPMC\br
Nankai University\br
Tianjin\br
China}
\email{heyingwang@mail.nankai.edu.cn}



\date{January 1, 2004}

\begin{abstract}
We study Gabor phase retrieval for bandlimited functions in Paley-Wiener spaces.
We establish sharp criteria for phase retrieval in terms of the convergence exponent of the sampling set. 
In particular, we show that phase retrieval holds when the convergence exponent exceeds \(1\), whereas it fails when the exponent is below \(1\). 
For uniform lattice sampling, we further establish a necessary and sufficient condition for phase retrieval: the sampling interval \(a\) must satisfy \(a\leq 1/(4B)\), where \(B\) denotes the bandwidth.
These results provide a sharp characterization of Gabor phase retrieval for uniform lattices and identify the critical role of the convergence exponent for general sampling sets.
\end{abstract}

\maketitle
\section{Introduction}
Phase retrieval concerns the recovery of a signal from the magnitudes of its measurements. In recent years, this problem is widely studied because of its applications in signal processing, time-frequency analysis, and imaging.

For \(f\in L^2(\mathbb R)\), the Gabor transform is defined by
\begin{equation}\label{eq:gabor}
\mathcal Gf(x,\omega)
=
\int_{\mathbb R}
f(t)\phi(t-x)e^{-2\pi i t\omega}\,dt,
\qquad (x,\omega)\in\mathbb R^2,
\end{equation}
where
\(
\phi(t)=2^{1/4}e^{-\pi t^2}
\)
is the Gaussian window, which is invariant under the
Fourier transform.
Gabor phase retrieval asks whether \(f\) can be uniquely recovered, up to a global phase factor, from the magnitudes of its Gabor transform sampled on a set \(\Lambda\subseteq\mathbb{R}^2\).

McDonald \cite{Y} studied phase retrieval of entire
functions and discussed applications to bandlimited
signals.
Building on this connection, Wellershoff \cite{K}
characterized phase retrieval of finite-order entire
functions from magnitude measurements on two lines
and established further results for parallel lines,
with applications to Gabor phase retrieval.
For Gabor phase retrieval, Alaifari and Wellershoff \cite{RM} constructed counterexamples to show that no regular lattice sampling can guarantee unique recovery for all signals in \(L^2(\mathbb{R})\).
However, 
under the additional assumption of bandlimitedness, 
Alaifari and Wellershoff \cite{A} showed that real-valued, bandlimited, square-integrable signals with bandwidth \(B>0\) can be recovered up to a global sign factor from the magnitudes of their Gabor transforms sampled on \(\frac{1}{4B}\mathbb{Z}\times\{0\}\). 
Moreover,
Grohs and Liehr \cite{PL} extended this result to complex-valued signals, showing that bandlimited, square-integrable signals whose Fourier transforms belong to \(L^4\) can be uniquely recovered from their Gabor magnitude measurements sampled on 
\(\frac{1}{4B}\mathbb{Z}\times\mathbb{Z}\). 
Subsequently, Wellershoff~\cite[Theorem~5]{M}
proved that bandlimited signals can be uniquely
recovered from Gabor transform magnitudes sampled
at twice the Nyquist rate in two frequency bins.
More recently, Chen, Lu, and Sun \cite{SC} studied
sampling density for Gabor phase retrieval in
\(L^2(\mathbb R)\). They established uniqueness and
nonuniqueness results for several structured sampling
sets, including power lattices and discrete samples on intersecting or parallel lines.

In this paper, we study Gabor phase retrieval in the
Paley--Wiener space of bandlimited functions
\[
PW_{B}^{2}
=
\left\{
f\colon\mathbb{C}\to\mathbb{C}
\,\bigg|\,
\exists F\in L^{2}([-B,B])\
\forall z\in\mathbb{C}:
f(z)=\int_{-B}^{B}F(\xi)e^{2\pi i\xi z}\,d\xi
\right\}.
\]
Our aim is to characterize the time sampling sets
that yield Gabor phase retrieval from measurements
on two frequency lines. Unlike the specific sampling
configurations considered in \cite{SC}, we allow
general discrete time sampling sets and characterize
their uniqueness properties in terms of the convergence
exponent.
The main results have two parts. First, we identify \(1\) as the sharp critical value of the convergence exponent \(\rho(\Lambda)\) for Gabor phase retrieval from general sampling sets: phase retrieval holds when \(\rho(\Lambda)>1\) and fails when \(\rho(\Lambda)<1\). Moreover, we consider the critical case of uniform lattices and establish a necessary and sufficient condition for phase retrieval, thereby identifying the exact critical sampling interval.
First, recall that the convergence exponent of a set \(\Gamma=\{z_n: n\geq1, z_n\neq 0\}\), defined by
\begin{equation}\label{eq:rhointro}
 \rho_{\Gamma}=
\inf\left\{
\alpha>0:
\sum_n\frac{1}{|z_n|^\alpha}<\infty
\right\},
\end{equation}
This exponent measures polynomial growth
of the counting function; it does not record the local spacing or the
lower Beurling density. 

\begin{thm}\label{thm:main}
Let $B>0$, let $\omega_0,\omega_1\in\R$ be distinct, and let
$\Lambda\subset\R$ have no finite accumulation point.
\begin{enumerate}
\item If $\rho_\Lambda>1$, then $\Lambda\times\{\omega_0,\omega_1\}$
yields phase retrieval in $PW_B^2$.
\item If $\rho_\Lambda<1$, there exists $0\ne f\in PW_B^2$ such that
\[
 \G f(\lambda,\omega_j)=0,
 \qquad \lambda\in\Lambda,\quad j=0,1.
\]
In particular, phase retrieval fails.
\item For $\Lambda=a\Z$, $a>0$, phase retrieval holds if and only if
$a\leq 1/(4B)$. If $a>1/(4B)$, there exist $f,g\in PW_B^2$ with
$f\not\sim g$ such that
\[
 |\G f(na,\omega)|=|\G g(na,\omega)|,
 \qquad n\in\Z,\quad\omega\in\R.
\]
\end{enumerate}
\end{thm}

Here $f\sim g$ means $f=cg$ for some $c\in\C$ with $|c|=1$.
Since every lattice $a\Z$ has convergence exponent one, the last part
also shows that the exponent alone cannot decide phase retrieval at its
critical value. For irregular sets, our results give sufficient conditions
and obstructions without asserting a complete characterization.

\section{Preliminaries}
We collect some preliminary results that will be used
throughout the paper, including the Paley--Wiener
theorem, the WSK sampling theorem(see \cite{A}), and some basic notions from the theory of
entire functions(\cite{R}).

\begin{thm}(Paley-Wiener theorem)
Let $B > 0$. Then, the following are equivalent:
\begin{enumerate}
    \item $f \in \mathrm{PW}_{B}^{2}$.
    \item $f$ is an entire function such that there exists a constant $c > 0$ for which
    \[
    |f(z)| \leq c e^{2\pi B |z|},\quad z \in \mathbb{C},
    \]
    and
    \[
    \int_{\mathbb{R}} |f(t)|^{2} \,\mathrm{d}t < \infty.
    \]
\end{enumerate}
\end{thm}
.

\begin{thm}(WSK sampling theorem)
Let $B > 0$ and $f \in \mathrm{PW}_{B}^{2}$. Then, we have
\[
f(t) = \sum_{n\in\mathbb{Z}} f\left(\frac{n}{2B}\right) \operatorname{sinc}(2Bt - n),\quad t\in\mathbb{R}.
\]
\end{thm}

We shall use the following identity for the Gabor
transform, which will be used repeatedly. For every
\(f\in L^2(\mathbb R)\),
\begin{equation}\label{Fourier-Gabor}
e^{2\pi ix\omega}\mathcal Gf(x,\omega)
=
\int_{\mathbb R}
\widehat f(\xi)\phi(\xi-\omega)e^{2\pi ix\xi}\,d\xi,
\end{equation}
The identity follows from the Fourier inversion formula
and the Fourier transform of the Gaussian.
In particular, if \(f\in PW_B^2\), then
\(\operatorname{supp}\widehat f\subseteq[-B,B]\), and
the integral in \eqref{Fourier-Gabor} can be restricted
to \([-B,B]\).

We also recall some basic notions from the theory of
entire functions. 
Let \(\Lambda\subset\mathbb{R}^{2}\) have no finite accumulation
point. Its counting function is
\[
n_{\Lambda}(r)
=
\#\{\lambda\in\Lambda:|\lambda|\leq r\},
\]
where \(\#\) denotes cardinality. 


For a nonconstant entire function \(f\), its order is
\[
\varrho
=
\limsup_{r\to\infty}
\frac{\log\log M(r)}{\log r},
\]
where
\[
M(r)=\max_{|z|\leq r}|f(z)|.
\]
The type $\tau$ of an entire function $f$ with positive order $\varrho<\infty$ is defined by
\[
\tau=\limsup_{r\to\infty}\frac{\log M(r)}{r^\varrho}.
\]
Nonzero constant functions are assigned order zero.

The following result relates the order of an entire
function to the convergence exponent of its zeros
(see \cite[Theorem~2.5.18]{R}).
\begin{lem}
Let \(F\) be a non-zero entire function of order
\(\varrho\), where \(0\leq\varrho<\infty\).
Let \(\{z_n\}\) denote its non-zero zeros,
counted with multiplicities. Then
\[
\rho_{\{z_n\}}\leq\varrho.
\]
In particular, if
\(
\sum_{n=1}^{\infty}\frac{1}{|z_n|}=\infty,
\)
then \(\varrho\geq1\).
\end{lem}

\section{Uniqueness and nonuniqueness}

The following result characterizes phase retrieval from
Gabor magnitudes on two frequency lines.

\begin{lem}[\cite{M}, Theorem~5]
\label{lem:two-frequency}
Let \(B>0\), let \(\omega_0,\omega_1\in\mathbb R\)
be such that \(\omega_0<\omega_1\), and let
\(f,g\in PW_B^2\).
Then \(f\sim g\) if (and only if)
\[
|\mathcal Gf|=|\mathcal Gg|
\quad\text{on}\quad
\frac{1}{4B}\mathbb Z\times\{\omega_0,\omega_1\}.
\]
\end{lem}

\subsection{Uniqueness when \texorpdfstring{\(\rho_\Lambda>1 \)}%
{the convergence exponent is greater than one}}

We first establish a uniqueness result for sampling
sets with convergence exponent greater than one.

\begin{thm}
\label{thm:exponent-greater-one}
Let \(B>0\), let \(\omega_0,\omega_1\in\mathbb R\)
satisfy \(\omega_0<\omega_1\), and let
\(\Lambda\subset\mathbb R\) be a discrete set such that
\[
\rho_\Lambda>1.
\]
For \(f,g\in PW_B^2\), one has \(f\sim g\) if and only if
\[
|\mathcal Gf(\lambda,\omega_j)|
=
|\mathcal Gg(\lambda,\omega_j)|,
\qquad \lambda\in\Lambda,\quad j=0,1.
\]
\end{thm}

\begin{proof}
The forward implication follows from linearity.
For the converse, suppose that
\[
|\mathcal Gf(\lambda,\omega_j)|
=
|\mathcal Gg(\lambda,\omega_j)|,
\qquad \lambda\in\Lambda,\quad j=0,1,
\]
and fix \(j\in\{0,1\}\).
By \cite[Lemma~1]{M}, the functions
\[
x\mapsto|\mathcal Gf(x,\omega_j)|^2,
\qquad
x\mapsto|\mathcal Gg(x,\omega_j)|^2
\]
belong to \(PW_{2B}^2\).

Define
\[
h_{f,\omega}(x)
=
|\mathcal Gf(x,\omega)|^2,
\qquad x\in\mathbb R.
\]
Since \(h_{f,\omega}\in PW_{2B}^2\), its Fourier transform
belongs to \(L^2(\mathbb R)\) and is supported in
\([-2B,2B]\).
By the Cauchy--Schwarz inequality,
\[
\|\widehat{h_{f,\omega}}\|_{L^1([-2B,2B])}
\leq
(4B)^{1/2}
\|\widehat{h_{f,\omega}}\|_{L^2([-2B,2B])}
<\infty.
\]

For \(z\in\mathbb C\), define
\[
F_{f,\omega}(z)
=
\int_{-2B}^{2B}
\widehat{h_{f,\omega}}(\xi)e^{2\pi iz\xi}\,d\xi.
\]
Let \(K\subset\mathbb C\) be compact.
For \(z\in K\) and \(\xi\in[-2B,2B]\),
\[
|e^{2\pi iz\xi}|
\leq
e^{4\pi B\sup_{z\in K}|\operatorname{Im}z|}.
\]
More generally, for every integer \(n\geq0\),
\[
\left|
(2\pi i\xi)^n
\widehat{h_{f,\omega}}(\xi)e^{2\pi iz\xi}
\right|
\leq
(4\pi B)^n
e^{4\pi B\sup_{z\in K}|\operatorname{Im}z|}
|\widehat{h_{f,\omega}}(\xi)|.
\]
The right-hand side is integrable and independent of
\(z\in K\).
Differentiation under the integral is therefore justified,
and
\[
F_{f,\omega}^{(n)}(z)
=
\int_{-2B}^{2B}
(2\pi i\xi)^n
\widehat{h_{f,\omega}}(\xi)e^{2\pi iz\xi}\,d\xi.
\]
Thus \(F_{f,\omega}\) is entire.

Furthermore,
\[
|F_{f,\omega}(z)|
\leq
\|\widehat{h_{f,\omega}}\|_1
e^{4\pi B|\operatorname{Im}z|}
\leq
\|\widehat{h_{f,\omega}}\|_1
e^{4\pi B|z|}.
\]
Hence \(F_{f,\omega}\) is of exponential type at most
\(4\pi B\).
By Fourier inversion and continuity,
\[
F_{f,\omega}(x)
=
|\mathcal Gf(x,\omega)|^2,
\qquad x\in\mathbb R.
\]
Define \(F_{g,\omega}\) in the same way.
It satisfies the same properties.

Now set
\[
K_j(z)
=
F_{f,\omega_j}(z)-F_{g,\omega_j}(z).
\]
The difference \(K_j\) is also of exponential type.
Assume that \(K_j\not\equiv0\).
Then
\begin{equation}
\label{eq:Kj-order}
\varrho(K_j)\leq1.
\end{equation}

Let \(Z_{K_j}\) denote the nonzero zeros of \(K_j\),
counted with multiplicities.
For every \(\lambda\in\Lambda\),
\[
\begin{aligned}
K_j(\lambda)
&=
F_{f,\omega_j}(\lambda)
-
F_{g,\omega_j}(\lambda)\\
&=
|\mathcal Gf(\lambda,\omega_j)|^2
-
|\mathcal Gg(\lambda,\omega_j)|^2
=
0.
\end{aligned}
\]
Thus
\[
\Lambda\setminus\{0\}\subseteq Z_{K_j}.
\]
Consequently, for every \(p>0\),
\[
\sum_{z\in Z_{K_j}}\frac{1}{|z|^p}
\geq
\sum_{\lambda\in\Lambda\setminus\{0\}}
\frac{1}{|\lambda|^p},
\]
and hence
\begin{equation}
\label{eq:Kj-zero-lower}
\rho_{Z_{K_j}}\geq\rho_\Lambda>1.
\end{equation}

On the other hand, \cite[Theorem~2.5.18]{R} and
\eqref{eq:Kj-order} give
\begin{equation}
\label{eq:Kj-zero-upper}
\rho_{Z_{K_j}}
\leq
\varrho(K_j)
\leq1.
\end{equation}
Equations \eqref{eq:Kj-zero-lower} and
\eqref{eq:Kj-zero-upper} contradict each other.
Therefore \(K_j\equiv0\).

Since this argument applies to both \(j=0\) and \(j=1\),
we obtain
\[
F_{f,\omega_j}(z)
=
F_{g,\omega_j}(z),
\qquad z\in\mathbb C,\quad j=0,1.
\]
Restricting these entire extensions to the real axis gives
\[
|\mathcal Gf(x,\omega_j)|^2
=
|\mathcal Gg(x,\omega_j)|^2,
\qquad x\in\mathbb R,\quad j=0,1.
\]
Taking nonnegative square roots yields
\begin{equation}
\label{eq:full-frequency-lines}
|\mathcal Gf(x,\omega_j)|
=
|\mathcal Gg(x,\omega_j)|,
\qquad x\in\mathbb R,\quad j=0,1.
\end{equation}
In particular, the equality holds for
\(x=n/(4B)\), \(n\in\mathbb Z\). Thus
\[
|\mathcal Gf|=|\mathcal Gg|
\quad\text{on }
\frac{1}{4B}\mathbb Z\times\{\omega_0,\omega_1\}.
\]
Since \(f,g\in PW_B^2\) and \(\omega_0<\omega_1\),
\cite[Theorem~5]{M} implies that \(f\) and \(g\)
differ only by a constant phase factor, i.e., \(f\sim g\).
\end{proof}

\begin{rem}
For \(a>0\), consider
\[
\Lambda=\{0\}\cup\{\pm a\sqrt n:n=1,2,\ldots\}.
\]
For \(p>0\),
\[
\sum_{\lambda\in\Lambda\setminus\{0\}}
\frac{1}{|\lambda|^p}
=
\frac{2}{a^p}\sum_{n=1}^{\infty}\frac{1}{n^{p/2}}.
\]
The series converges for \(p>2\) and diverges for
\(0<p\leq2\). Hence
\[
\rho_\Lambda=2>1.
\]
Since \(\Lambda\) has no finite accumulation points,
Theorem~\ref{thm:exponent-greater-one} applies
for every \(a>0\).

This example connects our result with the square-root
sampling studied by Grohs and Liehr in \cite{GL}.
Their results establish STFT phase retrieval for
\(L^2\) signals on square-root lattices in time-frequency
space under suitable restrictions on the lattice scales.
In the present bandlimited setting, with the Gaussian
window, square-root sampling on only two distinct
frequency lines suffices, with no restriction on
the scale \(a>0\).
\end{rem}

\subsection{Nonuniqueness when \texorpdfstring{\(\rho_\Lambda<1 \)}
{the convergence exponent is less than one}}
Next, we show that phase retrieval fails when
\(\rho_\Lambda<1\).

\begin{thm}
\label{thm:exponent-less-one}
Let \(B>0\), let \(\omega_0,\omega_1\in\mathbb R\)
satisfy \(\omega_0<\omega_1\), and let
\(\Lambda\subset\mathbb R\) be a discrete set such that
\[
\rho_\Lambda<1.
\]
Then there exists a nonzero \(f\in PW_B^2\) satisfying
\[
\mathcal Gf(\lambda,\omega_j)=0,
\qquad \lambda\in\Lambda,\quad j=0,1.
\]
Consequently,
\(\Lambda\times\{\omega_0,\omega_1\}\)
does not yield phase retrieval in \(PW_B^2\).
\end{thm}

\begin{proof}
Choose \(q,s\) such that
\[
\rho_\Lambda<q<s<1.
\]
Consider
\[
\Gamma
=
(\Lambda-i\omega_0)\cup(\Lambda-i\omega_1).
\]
Since \(\omega_0\) and \(\omega_1\) are fixed, we have,
\[
|\lambda-i\omega_j|\asymp|\lambda|
\qquad (|\lambda|\to\infty).
\]
Therefore,
\[
\rho_\Gamma=\rho_\Lambda<q,
\]
and
\[
\sum_{\gamma\in\Gamma\setminus\{0\}}
|\gamma|^{-q}<\infty.
\]
Let \(m=1\) if \(0\in\Gamma\), and \(m=0\) otherwise.
Define
\[
P(z)
=
z^m
\prod_{\gamma\in\Gamma\setminus\{0\}}
\left(1-\frac{z}{\gamma}\right).
\]
Since \(q<1\), we also have
\[
\sum_{\gamma\in\Gamma\setminus\{0\}}
|\gamma|^{-1}<\infty.
\]
Indeed, \(|\gamma|^{-1}\leq|\gamma|^{-q}\)
for \(|\gamma|\geq1\), and only finitely many nonzero
points of \(\Gamma\) lie in the unit disk.
therefore the product converges locally uniformly and
defines a nonzero entire function with
\[
P(\lambda-i\omega_j)=0,
\qquad \lambda\in\Lambda,\quad j=0,1.
\]

For \(0<q<1\), there exists \(C_q>0\) such that
\[
\log(1+t)\leq C_qt^q,
\qquad t\geq0.
\]
It follows that
\[
\begin{aligned}
|P(z)|
&\leq
(1+|z|)^m
\prod_{\gamma\in\Gamma\setminus\{0\}}
\left(1+\frac{|z|}{|\gamma|}\right)\\
&\leq
(1+|z|)^m
\exp\left(
C_q|z|^q
\sum_{\gamma\in\Gamma\setminus\{0\}}
|\gamma|^{-q}
\right).
\end{aligned}
\]
Since \(m\in\{0,1\}\) and \(q>0\), there exists \(C>0\) such that
\[
|P(z)|\leq\exp\bigl(C(1+|z|)^q\bigr)
\]
for some \(C>0\).
In particular, \(P\) has exponential type zero.

Now we construct an entire factor that makes the product
square-integrable on the real axis.
Choose
\[
0<\varepsilon<2\pi B.
\]
Since \(s<1\), the series
\(\sum_{n=1}^{\infty}n^{-1/s}\) converges.
Choose \(d>0\) so that
\[
\sum_{n=1}^{\infty}d n^{-1/s}\leq\varepsilon,
\]
and put \(a_n=d n^{-1/s}\).
Define
\[
S(z)
=
\prod_{n=1}^{\infty}
\frac{\sin(a_nz)}{a_nz},
\]
with each factor extended analytically at the origin.

Since \(\sin w/w=1+O(w^2)\) as \(w\to0\) and
\(\sum_{n=1}^{\infty}a_n^2<\infty\), 
the infinite
product converges locally uniformly. 
Hence \(S\) is
a nonzero entire function with \(S(0)=1\).

Using
\[
\frac{\sin w}{w}
=
\frac12\int_{-1}^{1}e^{itw}\,dt,
\]
we obtain
\[
\left|\frac{\sin(a_nz)}{a_nz}\right|
\leq e^{a_n|\operatorname{Im}z|}.
\]
Applying this estimate to the finite products and
passing to the limit gives
\[
|S(z)|
\leq
\exp\left(
|\operatorname{Im}z|\sum_{n=1}^{\infty}a_n
\right)
\leq
e^{\varepsilon|\operatorname{Im}z|}.
\]

For real \(x\), every factor has modulus at most one.
Let
\[
N(x)
=
\left[
\left(\frac{d|x|}{2}\right)^s
\right].
\]
For \(1\leq n\leq N(x)\), we have
\[
n^{1/s}\leq\frac{d|x|}{2},
\]
and hence \(a_n|x|\geq2\). Thus,
\(
\left|\frac{\sin(a_nx)}{a_nx}\right|
\leq\frac{1}{a_n|x|}
\leq\frac12.
\)
It follows that
\[
|S(x)|
\leq
\prod_{n=1}^{N(x)}
\left|\frac{\sin(a_nx)}{a_nx}\right|
\leq 2^{-N(x)}.
\]
Since \([y]\geq y-1\), we further obtain
\[
|S(x)|
\leq2^{1-(d|x|/2)^s}
=2e^{-c|x|^s},
\qquad
c=(\log2)(d/2)^s>0.
\]

Set
\[
H(z)=P(z)S(z).
\]
Then \(H\not\equiv0\), and \(H\) vanishes on \(\Gamma\).
For real \(x\),
\[
|H(x)|
\leq
2\exp\bigl(C(1+|x|)^q-c|x|^s\bigr).
\]
Since \(s>q\), this implies
\[
H|_{\mathbb R}\in L^2(\mathbb R).
\]
For complex \(z\),
\[
|H(z)|
\leq
\exp\bigl(C(1+|z|)^q+\varepsilon|z|\bigr).
\]
As \(q<1\) and \(\varepsilon<2\pi B\), there exists
\(C'>0\) such that
\[
|H(z)|\leq C'e^{2\pi B|z|},
\qquad z\in\mathbb C.
\]
The Paley--Wiener theorem therefore gives \(H\in PW_B^2\).

Thus there exists a nonzero \(Q\in L^2([-B,B])\) such that
\[
H(z)
=
\int_{-B}^{B}Q(\xi)e^{2\pi i\xi z}\,d\xi.
\]
Define \(f\) by
\[
\widehat f(\xi)
=
e^{\pi\xi^2}Q(\xi),
\qquad \xi\in[-B,B],
\]
and \(\widehat f=0\) outside \([-B,B]\).
The factor \(e^{\pi\xi^2}\) is bounded and strictly
positive on \([-B,B]\).
Hence \(f\) is a nonzero function in \(PW_B^2\).

By the \eqref{Fourier-Gabor}, we obtain
\[
\begin{aligned}
e^{2\pi ix\omega}\mathcal Gf(x,\omega)
&=
\int_{-B}^{B}
\widehat f(\xi)\phi(\xi-\omega)e^{2\pi ix\xi}\,d\xi\\
&=
2^{1/4}
\int_{-B}^{B}
Q(\xi)e^{\pi\xi^2-\pi(\xi-\omega)^2}
e^{2\pi ix\xi}\,d\xi\\
&=
2^{1/4}e^{-\pi\omega^2}
\int_{-B}^{B}
Q(\xi)e^{2\pi\omega\xi}e^{2\pi ix\xi}\,d\xi\\
&=
2^{1/4}e^{-\pi\omega^2}H(x-i\omega).
\end{aligned}
\]
Since
\[
H(\lambda-i\omega_j)=0,
\qquad \lambda\in\Lambda,\quad j=0,1,
\]
we conclude that
\[
\mathcal Gf(\lambda,\omega_j)=0,
\qquad \lambda\in\Lambda,\quad j=0,1.
\]

Finally, take \(g=0\).
Then
\[
|\mathcal Gf(\lambda,\omega_j)|
=
|\mathcal Gg(\lambda,\omega_j)|
=
0
\]
while \(f\not\sim g\). This shows that phase retrieval fails on \(\Lambda\times\{\omega_0,\omega_1\}\).
\end{proof}

\begin{rem}
For \(\alpha>0\), consider
\[
\Lambda_\alpha
=
\{0\}\cup\{\pm n^\alpha:n=1,2,\ldots\}.
\]
For \(p>0\),
\[
\sum_{\lambda\in\Lambda_\alpha\setminus\{0\}}
\frac{1}{|\lambda|^p}
=
2\sum_{n=1}^{\infty}\frac{1}{n^{\alpha p}}.
\]
This series converges if and only if \(\alpha p>1\).
Thus
\[
\rho_{\Lambda_\alpha}=\frac1\alpha.
\]
Since \(\Lambda_\alpha\) is discrete,
Theorem~\ref{thm:exponent-less-one} implies that
\(\Lambda_\alpha\times\{\omega_0,\omega_1\}\)
does not yield phase retrieval in \(PW_B^2\)
when \(\alpha>1\).
For \(0<\alpha<1\), the same sampling set yields
phase retrieval in \(PW_B^2\) by
Theorem~\ref{thm:exponent-greater-one}.
The critical case \(\alpha=1\), for which
\(\Lambda_\alpha=\mathbb Z\), is not covered
by these two theorems.
\end{rem}

\subsection{The critical case: uniform lattices}

The preceding results do not address the critical case
\(\rho(\Lambda)=1\).
For uniform lattices, however, the convergence exponent
is always equal to \(1\), regardless of the lattice
parameter. Indeed, for \(a>0\),
\[
\sum_{\lambda\in a\mathbb Z\setminus\{0\}}
\frac{1}{|\lambda|^p}
=
\frac{2}{a^p}\sum_{n=1}^{\infty}\frac{1}{n^p},
\]
and hence
\[
\rho(a\mathbb Z)=1.
\]
Nevertheless, phase retrieval depends on \(a\). The following theorem establishes that phase retrieval holds if and only if \(a\leq 1/(4B)\), identifying \(1/(4B)\) as the exact critical value.

\begin{thm}
\label{thm:lattice-threshold}
Let \(B>0\), let \(a>0\), and let
\(\omega_0,\omega_1\in\mathbb R\) satisfy
\(\omega_0<\omega_1\).
Then
\[
a\mathbb Z\times\{\omega_0,\omega_1\}
\]
yields phase retrieval in \(PW_B^2\) if and only if
\[
a\leq\frac{1}{4B}.
\]
If \(a>1/(4B)\), there exist \(f,g\in PW_B^2\)
with \(f\not\sim g\) such that
\[
|\mathcal Gf(na,\omega)|
=
|\mathcal Gg(na,\omega)|,
\qquad n\in\mathbb Z,\quad\omega\in\mathbb R.
\]
\end{thm}

\begin{proof}
Suppose first that \(a\leq1/(4B)\), and let
\(f,g\in PW_B^2\) satisfy
\[
|\mathcal Gf(na,\omega_j)|
=
|\mathcal Gg(na,\omega_j)|,
\qquad n\in\mathbb Z,\quad j=0,1.
\]
By \cite[Lemma~1]{M},
\[
H_j(x)
=
|\mathcal Gf(x,\omega_j)|^2
-
|\mathcal Gg(x,\omega_j)|^2
\]
belongs to \(PW_{2B}^2\).
Since
\[
2B\leq\frac{1}{2a},
\]
we have
\[
PW_{2B}^2\subseteq PW_{1/(2a)}^2.
\]
Applying the WSK sampling theorem in \(PW_{1/(2a)}^2\)
gives
\[
H_j(x)
=
\sum_{n\in\mathbb Z}
H_j(na)\operatorname{sinc}\left(\frac{x}{a}-n\right).
\]
Every sample \(H_j(na)\) is zero, so \(H_j=0\).
Therefore,
\[
|\mathcal Gf(x,\omega_j)|
=
|\mathcal Gg(x,\omega_j)|,
\qquad x\in\mathbb R,\quad j=0,1.
\]
In particular, the magnitudes agree on
\[
\frac{1}{4B}\mathbb Z\times\{\omega_0,\omega_1\},
\]
and Lemma~\ref{lem:two-frequency} gives \(f\sim g\).

Now suppose that \(a>1/(4B)\), and put
\[
\delta=\frac{1}{2a}<2B.
\]
Choose
\[
0<\ell<\min\{\delta,2B-\delta\},
\qquad
E=[-B,-B+\ell].
\]
Then \(E\) and \(E+\delta\) are disjoint intervals
contained in \([-B,B]\).

Take \(0\neq U\in L^2(E)\).
Define \(u,v\in PW_B^2\) by
\[
\widehat u(\xi)
=
\begin{cases}
U(\xi),&\xi\in E,\\
0,&\xi\notin E,
\end{cases}
\]
and
\[
\widehat v(\xi+\delta)
=
\begin{cases}
i e^{2\pi\delta\xi}U(\xi), & \xi\in E,\\
0, & \xi\notin E.
\end{cases}
\]
The weight \(e^{2\pi\delta\xi}\) is bounded on \(E\), so
both Fourier transforms belong to \(L^2(\mathbb R)\)
and are supported in \([-B,B]\).
Moreover, \(u\) and \(v\) are nonzero and have disjoint
Fourier supports.

For fixed \(\omega\in\mathbb R\), define
\[
U_{u,\omega}(x)
=
e^{2\pi ix\omega}\mathcal Gu(x,\omega),
\qquad
U_{v,\omega}(x)
=
e^{2\pi ix\omega}\mathcal Gv(x,\omega).
\]
By the \eqref{Fourier-Gabor},
we obtain
\[
U_{u,\omega}(x)
=\int_E U(\xi)\phi(\xi-\omega)e^{2\pi ix\xi}\,d\xi.
\]

Similarly, applying the same identity to \(v\), we have
\[
\begin{aligned}
U_{v,\omega}(x)
&=
\int_{E+\delta}
\widehat v(\eta)\phi(\eta-\omega)e^{2\pi ix\eta}\,d\eta\\
&=
\int_E
\widehat v(\xi+\delta)
\phi(\xi+\delta-\omega)
e^{2\pi ix(\xi+\delta)}\,d\xi\\
&=
i e^{2\pi i\delta x}
\int_E e^{2\pi\delta\xi}U(\xi)
\phi(\xi+\delta-\omega)e^{2\pi ix\xi}\,d\xi,
\end{aligned}
\]
where the second equality follows from the change of variables
\(\eta=\xi+\delta\), and the last equality follows from the definition of
\(\widehat v\).

Since
\[
\frac{\phi(\xi+\delta-\omega)}
     {\phi(\xi-\omega)}
=
\exp\left(
-\pi\bigl[(\xi+\delta-\omega)^2-(\xi-\omega)^2\bigr]
\right)
\]
and
\[
(\xi+\delta-\omega)^2-(\xi-\omega)^2
=
2\delta(\xi-\omega)+\delta^2,
\]
we obtain
\[
e^{2\pi\delta\xi}\phi(\xi+\delta-\omega)
=
e^{2\pi\delta\omega-\pi\delta^2}\phi(\xi-\omega).
\]
Set
\[
c_\omega=e^{2\pi\delta\omega-\pi\delta^2}>0.
\]
Then
\[
U_{v,\omega}(x)
=
i c_\omega e^{2\pi i\delta x}U_{u,\omega}(x).
\]
By the definition of \(U_{u,\omega}\) and \(U_{v,\omega}\), we obtain
\[
\mathcal Gv(x,\omega)
=
i c_\omega e^{2\pi i\delta x}\mathcal Gu(x,\omega).
\]

At \(x=na\),
\[
e^{2\pi i\delta na}
=
e^{\pi in}
=
(-1)^n,
\]
so
\[
\mathcal Gv(na,\omega)
=
i(-1)^n c_\omega\mathcal Gu(na,\omega).
\]
Now define
\[
f=u+v,\qquad g=u-v.
\]
By linearity,
\[
\mathcal Gf(na,\omega)
=
\bigl(1+i(-1)^n c_\omega\bigr)\mathcal Gu(na,\omega)
\]
and
\[
\mathcal Gg(na,\omega)
=
\bigl(1-i(-1)^n c_\omega\bigr)\mathcal Gu(na,\omega).
\]
Because \(c_\omega\) is real,
\[
\left|1+i(-1)^n c_\omega\right|^2
=
\left|1-i(-1)^n c_\omega\right|^2
\]
Therefore,
\[
|\mathcal Gf(na,\omega)|
=
|\mathcal Gg(na,\omega)|,
\qquad n\in\mathbb Z,\quad\omega\in\mathbb R.
\]

It remains to show that \(f\not\sim g\).
Suppose that \(f=cg\) for some \(|c|=1\).
Then
\[
(1-c)u+(1+c)v=0.
\]
The functions \(u\) and \(v\) are nonzero and have
disjoint Fourier supports, so they are linearly independent.
It follows that
\[
1-c=0,\qquad 1+c=0,
\]
which is impossible.
Thus \(f\not\sim g\).
\end{proof}

\begin{rem}
To construct two inequivalent signals with identical Gabor
transform magnitudes on \(a\mathbb Z\times\mathbb R\), we
consider signals of the form \(f=u+v\) and \(g=u-v\).
Indeed, the identity
\[
|\mathcal G(u+v)|^2-|\mathcal G(u-v)|^2
=
4\operatorname{Re}\bigl(
\mathcal Gu\,\overline{\mathcal Gv}
\bigr)
\]
shows that it suffices to find nonzero \(u,v\in PW_B^2\)
such that
\[
\operatorname{Re}\bigl(
\mathcal Gu(na,\omega)
\overline{\mathcal Gv(na,\omega)}
\bigr)=0
\]
for every \(n\in\mathbb Z\) and \(\omega\in\mathbb R\).
We achieve this by choosing \(v\) so that its Gabor transform
differs from that of \(u\) by a purely imaginary factor at
the sampling points.

The two disjoint spectral intervals can be chosen with
positive length inside \([-B,B]\) if and only if
\(\delta<2B\), or equivalently \(a>1/(4B)\).
Since \(u\) and \(v\) are nonzero and have disjoint Fourier
supports, \(f\) and \(g\) are not equivalent up to a
global phase. At the endpoint \(a=1/(4B)\), uniqueness
follows from the sufficiency part of the theorem.
\end{rem}

\subsection{General uniqueness sets and density conditions}
In this section, we establish a uniqueness result for general sampling sets and derive a sufficient condition in terms of Beurling density.

A set \(X\subset\mathbb R\) is a uniqueness set for
\(PW_B^2\) if
\[
f\in PW_B^2,\qquad
f(x)=0\quad\text{for all }x\in X
\quad\Longrightarrow\quad f=0.
\]
This definition does not require \(X\) to be separated.

To apply this result through sampling theory, recall that
a set \(X\subset\mathbb R\) is separated if
\[
\inf_{\substack{x,y\in X\\x\neq y}}|x-y|>0.
\]
A separated set \(X\) is a sampling set for \(PW_B^2\)
if there exist \(C_1,C_2>0\) such that
\[
C_1\|f\|_2^2
\leq
\sum_{x\in X}|f(x)|^2
\leq
C_2\|f\|_2^2,
\qquad f\in PW_B^2.
\]
Every sampling set is a uniqueness set.

The lower Beurling density is defined by
\[
D^{-}(\Lambda)
=
\liminf_{R\to\infty}\inf_{x\in\mathbb R}
\frac{\#\bigl(\Lambda\cap[x-R,x+R]\bigr)}{2R}.
\]
We recall the following result.

\begin{lem}[\cite{KG}, Theorem~1.1; \cite{H}, Theorem~3]
\label{lem:sampling-density}
(a) If \(\Lambda\subseteq\mathbb R\) is separated and
\(D^{-}(\Lambda)>2B\), then \(\Lambda\) is a sampling set
for \(PW_B^2\).

(b) Conversely, if \(\Lambda\) is a sampling set for
\(PW_B^2\), then \(D^{-}(\Lambda)\geq2B\).
\end{lem}
\begin{thm}
\label{thm:uniqueness-set}
Let \(B>0\), let \(\omega_0,\omega_1\in\mathbb R\)
satisfy \(\omega_0<\omega_1\), and let
\(\Lambda\subset\mathbb R\) be separated with
\(D^{-}(\Lambda)>4B\).
For \(f,g\in PW_B^2\), one has \(f\sim g\) if and only if
\[
|\mathcal Gf|=|\mathcal Gg|
\quad\text{on }\Lambda\times\{\omega_0,\omega_1\}.
\]
\end{thm}

\begin{proof}
The forward implication follows from linearity.
For the converse, suppose that the sampled magnitudes agree.
By Lemma~\ref{lem:sampling-density}(a),
\(\Lambda\) is a sampling set, and hence a uniqueness set,
for \(PW_{2B}^2\).

For \(j=0,1\), define
\[
F_j(x):=|\mathcal V_\phi f(x,\omega_j)|^2,
\qquad
G_j(x):=|\mathcal V_\phi g(x,\omega_j)|^2.
\]
For fixed \(\omega\), the mapping
\[
x\mapsto e^{2\pi ix\omega}\mathcal V_\phi f(x,\omega)
\]
is the inverse Fourier transform of
\(\widehat f\,T_\omega\phi\), which is square-integrable
and supported in \([-B,B]\).
Hence this mapping belongs to \(PW_B^2\) and is bounded.
Since the exponential factor has modulus one,
\[
|\mathcal V_\phi f(\cdot,\omega)|^2\in L^2(\mathbb R).
\]
Taking the modulus squared corresponds to convolution
with the reflected complex conjugate in the Fourier domain, so
\[
\operatorname{supp}
\widehat{|\mathcal V_\phi f(\cdot,\omega)|^2}
\subseteq[-2B,2B].
\]
The same argument applies to \(g\). Consequently,
\[
F_j,G_j\in PW_{2B}^2.
\]

From the hypothesis,
\[
F_j(x)=G_j(x),
\qquad x\in \Lambda,\quad j=0,1.
\]
Set \(H_j:=F_j-G_j\). Then \(H_j\in PW_{2B}^2\)
and \(H_j|_\Lambda=0\).
Since \(\Lambda\) is a uniqueness set for \(PW_{2B}^2\),
we have \(H_j\equiv0\). Thus
\[
|\mathcal V_\phi f(x,\omega_j)|^2
=
|\mathcal V_\phi g(x,\omega_j)|^2,
\qquad x\in\mathbb R,\quad j=0,1.
\]
Both sides are nonnegative, so
\[
|\mathcal V_\phi f(x,\omega_j)|
=
|\mathcal V_\phi g(x,\omega_j)|,
\qquad x\in\mathbb R,\quad j=0,1.
\]
In particular, equality holds on
\(\frac{1}{4B}\mathbb Z\times\{\omega_0,\omega_1\}\).
Then Lemma~\ref{lem:two-frequency} gives \(f\sim g\).
\end{proof}

\section*{Statements and Declarations}
The author states that there is no conflict of interest. No datasets were generated or analyzed during the current study.



\end{document}